\documentclass[a4paper]{amsart}
\usepackage{amsfonts,amsmath, amssymb, amsthm,amscd,mathtools,multicol,tikz, tikz-cd,caption,enumerate,mathrsfs,thmtools,cite}
\usetikzlibrary{arrows,chains,matrix,positioning,scopes}
\usepackage{graphicx}

\usepackage[colorlinks=true, linkcolor=blue, citecolor=blue, urlcolor=blue]{hyperref}
\usepackage{xcolor}
\usepackage{fullpage}
\usepackage{comment}

\usepackage{kerkis}
\makeatletter
\makeindex

\declaretheoremstyle[headfont=\normalfont]{normalhead}
\newtheorem{theorem}{Theorem}[section]

\newtheorem{fact}[theorem]{Fact}
\newtheorem{claim}{Claim} [section]
\newtheorem{proposition}[theorem]{Proposition}
\newtheorem*{theorem*}{Theorem} 
\newtheorem{corollary}[theorem]{Corollary}
\newtheorem{definition}[theorem]{Definition}
\newtheorem{lemma}[theorem]{Lemma}
\newtheorem{remark}[theorem]{Remark}
\theoremstyle{remark}
\newtheorem{example}[theorem]{Example} 
 
\newtheorem{conjecture}{\bf{Conjecture}}
\newtheorem{question}{\bf Question}[section]
\numberwithin{equation}{section}
\newtheorem*{claim*}{Claim}

\newcommand{\bt}{\begin{theorem}}
	\newcommand{\et}{\end{theorem}}
\newcommand{\bts}{\begin{theorem*}}
	\newcommand{\ets}{\end{theorem*}}
\newcommand{\bco}{\begin{corollary}}
	\newcommand{\eco}{\end{corollary}}
\newcommand{\bd}{\begin{definition}}
	\newcommand{\ed}{\end{definition}}
\newcommand{\bp}{\begin{problem}}
	\newcommand{\ep}{\end{problem}}
\newcommand{\bl}{\begin{lemma}}
	\newcommand{\el}{\end{lemma}}
\newcommand{\bprop}{\begin{proposition}}
	\newcommand{\eprop}{\end{proposition}}
   \newcommand{\br}{\begin{remark}}
	\newcommand{\er}{\end{remark}}
\newcommand{\bpf}{\begin{proof}}
	\newcommand{\epf}{\end{proof}}
\newcommand{\bex}{\begin{example}}
	\newcommand{\eex}{\end{example}}

\begin{document}
\begin{titlepage}
\begin{center}
   {\LARGE \textbf{Squarefree monomial ideals with linear quotients}} \\
    \vspace{1cm}
    
Mansi Mittal \textsuperscript{1}, Kumari Saloni\textsuperscript{1} \\
    \textsuperscript{1}Department of Mathematics, Indian Institute of Technology Patna, Patna, 801106, Bihar, India. \\

    \vspace{0.5cm}

    \textit{Emails:} \\
     Mansi Mittal : \texttt{mansi2321ma02@iitp.ac.in} \\
    Kumari Saloni (Corresponding Author) : \texttt{ksaloni@iitp.ac.in}

    \textbf{Abstract:} In this paper, we prove that if a squarefree monomial ideal $I\subseteq K[x_1,\ldots,x_n]$, generated in distinct degrees, has componentwise linear quotients, then $I$ has linear quotients. Our result partially answers a question asked by Jahan and Zheng in \cite{MR2557882}.  We also give an example to negate the fact that componentwise linear monomial ideals have linear quotients. 
    \vspace{0.5cm}
    
  
    \textbf{Declaration:} Both authors declare equal contribution to this paper. \\

    \textbf{Acknowledgement:} The first author is supported by a UGC fellowship, NTA Ref. No. $201610030717$, Govt. of India, and the second author is supported by 
    SERB Power grant No. $\mbox{SPG}/2022/002099$, Govt. of India. 

\end{center}
\end{titlepage}

    \title{Squarefree Monomial Ideals with Linear Quotients}
	\author{Mansi Mittal and Kumari Saloni}
\thanks{ The first author is supported by a UGC fellowship NTA Ref. No. 201610030717, Govt. of India. The second author is supported by SERB Power grant No.: $\mbox{SPG}/2022/002099$, Govt. of India. Both the authors acknowledge the financial support from DST, Govt. of India, under the Fund for Improvement of S\&T Infrastructure (FIST) scheme [File no. SR/FST/MS-II/2022/119].}
\thanks{ The authors declare equal contribution in this paper.}
 
	\address{Department of Mathematics, Indian Institute of Technology Patna, Bihar, $801106$, India}
\email{ksaloni@iitp.ac.in}

\address{Department of Mathematics, Indian Institute of Technology Patna, Bihar, $801106$, India}
\email{mansi_2321ma02@iitp.ac.in}

	\begin{abstract}
In this paper, we prove that if a squarefree monomial ideal $I\subseteq K[x_1,\ldots,x_n]$, generated in distinct degrees, has componentwise linear quotients, then  $I$ has linear quotients. Our result partially answers a question asked by Jahan and Zheng in \cite{MR2557882}. We also give an example to negate the fact that componentwise linear monomial ideals have linear quotients. 
\end{abstract}	
	\maketitle
\section{Introduction}\label{Intro}

Let  $S=K\left[x_1, \ldots, x_n\right]$ be the polynomial ring in $n$ variables over an arbitrary field $K$ and $I=\mathop\oplus\limits_{j\geq 0} I_j$ be a graded ideal of $S$. A graded ideal $I \subseteq S$ is said to have {\it{linear quotients}} if there exists an ordering $u_1, \ldots, u_m$ of its homogenous generators such that the colon ideals $(\left(u_1, \ldots, u_{i-1}\right): u_i)$ are generated by a subset of the variables for each $i=2, \ldots, m$.  The notion of ideals with linear quotients were introduced by Herzog and Takayama\cite{MR1918513} while discussing free resolutions of monomial ideals as iterated
mapping cones. The iterated mapping cone construction provides an inductive method to compute a resolution of a monomial ideal $I = (u_1, \ldots, u_n)$, using exact sequences involving colon ideals $I_{j-1} : u_j$. When these colon ideals are generated by subsets of variables (i.e., $I$ has linear quotients), this method becomes particularly tractable. Examples of such classes of ideals are stable ideals, squarefree stable ideals, strongly stable ideals, Borel fixed ideals, matroidal ideals and polymatroidal ideals. It turns out that the free resolutions of monomial ideals with linear quotients, which can be obtained as iterated mapping cone,  have DG algebra structure. Then, it follows from the result of Buchsbaum and Eisenbud \cite{buchsbaum1977algebra} that BEH conjecture \cite{BUCHSBAUM197484} holds for all such ideals. Herzog and Hibi \cite[Proposition 8.2.1]{MR2724673} proved that if a graded ideal $I$, generated in the same degree $d$, has linear quotients, then it has a linear resolution. The converse of this is not true in general (see Example \ref{E1}). 
  However, Zheng \cite[Proposition 3.9]{MR2100472} proved that every facet  ideal $I(\Delta)$ of a pure simplicial tree $\Delta$ has a linear resolution if and only if $I(\Delta)$ has linear quotients. This naturally leads to the following 
question for the \emph{non‑pure} case:

\begin{question}\label{ques 2}Suppose $\Delta$ is a non‑pure simplicial tree and $I(\Delta)$ is its facet ideal. 
Is it true that $I(\Delta)$ has linear quotients if and only if $I(\Delta)$ is componentwise linear?
\end{question}
In 1999, Herzog and Hibi \cite{MR1704158} introduced componentwise linear ideals to study the 
  graded ideals whose minimal generators are not in the same degree. A graded ideal $I \subseteq S$ is said to be {\it{componentwise linear}} if $I_{\langle j\rangle}=I_jS,$ the ideal generated by all homogeneous polynomials of degree $j$ belonging to $I$, has a linear resolution for all $j\geq 0.$ Note that the property of having linear quotients depends on the choice of ordering of the minimal generators of $I$. An order of the minimal generators of $I$ for which $I$ has linear quotients is called an {\it{admissible order}}. In \cite[Theorem 8.2.15]{MR2724673}, it was  proved that if  $I$ has linear quotients with respect to some minimal homogenous system of generators of $I$ then $I$ is componentwise linear. Again, the converse of the statement is not true as evident by Example \ref{E2}. 
 However, if we consider the property of having linear quotients componentwise, then clearly it is a stronger condition than componentwise linearity. More formally, if $I_{\langle j\rangle}$  has linear quotients for each $j$ then we say that $I$ has {\it{componentwise linear quotients}} (see \cite{MR2557882}). In the same paper, Jahan and Zheng \cite[Theorem 2.7]{MR2557882} proved that if a monomial ideal $I$ has linear quotients, then it has componentwise linear quotients and asked whether the converse is true.  
\begin{question} \label{Question}
 If a monomial ideal has componentwise linear quotients, then does it admit linear quotients?
\end{question}
Many interesting results can be obtained as immediate consequences from the positive resolution of the above question. For instance, Bandari and Herzog \cite{MR3010115}   conjectured that {\it{componentwise polymatroidal ideals have linear quotients}}. In the same paper, they proved the conjecture  for ideals of componentwise Veronese type. Bandari and Qureshi \cite{bandari2023ideals} proved it in the two variables case and
for componentwise polymatroidal ideals with strong exchange property. Recently, Ficarra \cite{Ficarra2025} proved the conjecture in generality. It is well known that componentwise polymatroidal ideals have componentwise linear quotients and hence the conjecture easily follows from the Question \ref{Question}, if answered positively.

In \cite{AramovaHerzogHibi1998}, it was  proved that a componentwise lexsegement ideal $I$ is componentwise linear
if and only if $I$ has componentwise linear quotients. As a consequence of Question \ref{Question}, one obtains a class of ideals, i.e., componentwise lexsegement ideals,  which are componentwise linear if and only if they have linear quotients.  In 2007, Jahan and Zheng \cite{JahanZheng_prettyclean} proved that if a monomial ideal $I$ has linear quotients, then (1)  squarefree part of $I$ has linear quotients and (2) $I$ is  pretty
clean. As an immediate consequence of Question \ref{Question},  a 
monomial ideal with componenetwise linear quotients has both the above properties. However, the converse will not be true, see \cite{JahanZheng_prettyclean}, \cite{jahan2012monomial}.   

We hope that answering  Question \ref{Question} may lead to partially solve Question \ref{ques 2} for some classes of simplicial trees. To see this, suppose 
$I(\Delta)$ is componentwise linear, then one can polarize the components $I(\Delta)_{\langle j\rangle}$ of $I(\Delta)$ and see the polarizations as facet ideals of some  pure simplicial complexes, say $\Delta_j$, i.e., $(I(\Delta)_{\langle j \rangle})^{pol}=I(\Delta_j)$. In case, if $\Delta_j$ turn out to be a simplicial tree for each $j$, then by \cite[Proposition 3.9]{MR2100472},  the polarizations will have linear quotients. This gives that $I(\Delta)_{\langle j\rangle}$ has linear quotients for each $j$. In other words, $I(\Delta)$ has componentwise linear quotients. Now positive resolution of  Question \ref{Question} implies that $I(\Delta)$ has linear quotients. In these arguments, one needs to classify the simplicial complexes $\Delta$ for which $\Delta_j$ are simplicial trees for each $j$ which is a combinatorial problem.

Question \ref{Question} has been solved partially by many authors. For an ideal $I \subset S$, we denote the unique minimal set of monomial generators of $I$ by $G(I)$. In \cite[Proposition 2.9]{MR2557882}, it was proved that if a monomial ideal $I$ has componentwise linear quotients and for each component $I_{\langle j\rangle}$, there exists an admissible order $\sigma_j$ of $G\left(I_{\langle j\rangle}\right)$ with the property that the elements of $G\left(\mathfrak{m} I_{\langle j-1\rangle}\right)$ form the initial part of $\sigma_j$, then $I$ has linear quotients. A related concept is support-componentwise linear quotients,  which coincides with the notion of componentwise linear quotients for squarefree monomial ideals, see \cite{shen2014monomial}. 
Let I be a monomial ideal with support-componentwise linear quotients. Assume that for each component $I_{\langle j\rangle}$, there exists an admissible order $\sigma_j$ of $G\left(I_{\langle j\rangle}\right)$ with the property that the elements of $G\left(I_{\langle j\rangle} \wedge \mathfrak{m}\right)$ form the initial part of $\sigma_{j+1}$. Then by \cite[Proposition 3.17 ]{shen2014monomial},  $I$ has linear quotients with respect to a support-degree increasing admissible order. 

In this paper, we answer Question \ref{Question} for a large class of monomial ideals. The precise statement of our result is the following. 
\begin{theorem}\label{main-thm}
    Let $I$ be square free monomial ideal of $K[x_1,\ldots,x_n]$ minimally generated by monomials of distinct degrees. If $I$ has componentwise linear quotients, then $I$ has linear quotients.
\end{theorem}
Our proof is by induction and the key idea is to locate the component which fails to have linear quotients if the ideal itself does not have linear quotients. This paper is organised in five sections. In Section \ref{CE}, we present counterexamples showing that a monomial ideal may not have linear quotients even though it has linear resolution or it is componenetwise linear.  In Section \ref{Lemma}, we prove some
lemmas on the colon ideals for a squarefree monomial ideal minimally generated by two elements of distinct degrees. These results will serve 
as a preparation for the main theorem. In the last section, we prove Theorem \ref{main-thm} by induction on the number of generators of $I$. 
Examples are computed using Macaulay2. 

{\bf{Notation:}} We write $\mathfrak{m}=\left(x_1, \ldots, x_n\right)$ for the graded maximal ideal of $S$. For two monomials $u_1, u_2\in S$, the notation $(u_1:u_2)$ will mean either the monomial $\frac{u_1}{\gcd(u_1,u_2)}$ or the ideal generated by $\frac{u_1}{\gcd(u_1,u_2)}$ in $S$ as per the context.  We refer to \cite{MR2724673} for the undefined terms. 

\section{Examples}\label{CE}
We begin this section by gathering some standard facts which will be frequently used in our arguments through out the paper. Then we discuss two examples to emphasize that $$\text{linear resolution }\nRightarrow  \text{ linear quotients and}~~~ \text{componentwise linear}  \nRightarrow  \text{ linear quotients}.$$
\begin{fact}\label{fact 2.1}
\begin{enumerate}[(i)]
    \item\label{1} Let $u$, $v$ and $w$ be monomials in $S$ such that $\gcd(v,w) = 1.$ Then $$\gcd(u,vw) = \gcd(u,v )\gcd(u,w).$$
    
    \item \label{2} If $I$ and $J$ are monomial ideals then the colon ideal $I:J$ is a monomial ideal and 
    $$
I: J=\bigcap_{v \in G(J)} I:(v).
$$ Moreover, $(u:v)= \frac{u}{\gcd(u,v)}$ and $ \{u / \operatorname{gcd}(u, v): u \in G(I)\}$ is a set of generators for $I:(v)$.
\item  \label{3} Suppose $I \subseteq S $ is a monomial ideal with linear quotients. Then by \cite[Lemma 2.1]{MR2557882}, there exists a degree increasing admissible order for $G(I)$. Also, it follows from  \cite[Lemma 2.5]{MR2557882} that $\mathfrak{m}I$  has linear quotients.
\end{enumerate}
\end{fact}
\begin{example}\label{E1}
We recall an example from \cite[Remark 3]{MR407036} which has a linear resolution but does not have linear quotients. 
Let $S=K[x_1,x_2,x_3,x_4,x_5,x_6]$ and  $$I= \{ x_1x_2x_3, x_1x_2x_6, x_1x_3x_5, x_1x_4x_5, x_1x_4x_6, x_2x_3x_4, x_2x_4x_5, x_2x_5x_6, x_3x_4x_6, x_3x_5x_6\}$$ be the facet ideal of a pure simplicial complex  with six vertices. 
It was proved in \cite[Remark 3]{MR407036} that 
 $I$ has a linear resolution if and only if $\mathrm{char}K\neq 2$. Thus, when $\mathrm{char}K =2 $, $I$ does not have linear resolution and hence it does not have linear quotients. Since having linear quotients is independent of the characteristic of the field. We have that $I$ has a linear resolution but does not have linear quotients if $\mathrm{char}K\neq 2.$ 
By Macaulay2, its linear resolution is 

  \[
0 \to R(-5)^6 \xrightarrow{
\begin{pmatrix}
x_5 & x_6 & 0 & 0 & 0 & 0 \\
\vdots & \vdots & \vdots & \vdots & \vdots & \vdots \\
0 & 0 & 0 & 0 & x_1 & x_2 
\end{pmatrix}
} R(-4)^{15} \xrightarrow{
\begin{pmatrix}
 -x_4 & \cdots & 0 \\
 \vdots & \ddots & \vdots \\
 0 & \cdots & x_4
\end{pmatrix}
} R(-3)^{10} \xrightarrow{
(x_1x_2x_3 ~ \cdots ~ x_3x_5x_6)
} R \to 0.\]

\end{example}
We now give an example to show that componentwise linear ideals may not have linear quotients.
\begin{example}\sloppy \label{E2}
Let $K$ be a field and $\mathrm{char}K\neq 2.$  Let   $S=K[x_1,x_2,x_3,x_4,x_5,x_6,x_7]$  and $\mathfrak{m} = (x_1,x_2,x_3,x_4,x_5,x_6,x_7)$  be a maximal ideal of $S$. Let 
$$I= \{ x_1x_2x_3, x_1x_2x_6, x_1x_3x_5, x_1x_4x_5, x_1x_4x_6, x_2x_3x_4, x_2x_4x_5, x_2x_5x_6, x_3x_4x_6, x_3x_5x_6, x_1x_2x_4x_7\}$$
be an ideal of $S$ which is the facet ideal of a simplicial complex with seven vertices.  Here, 
  $I_{\langle 1\rangle} = I_{\langle 2\rangle} = (0)$ 
and $$I_{\langle 3\rangle}=\{ x_1x_2x_3, x_1x_2x_6, x_1x_3x_5, x_1x_4x_5, x_1x_4x_6, x_2x_3x_4, x_2x_4x_5, x_2x_5x_6, x_3x_4x_6, x_3x_5x_6\}.$$
By Macaulay2, we can calculate the betti table and the resolution of $I_{\langle 3\rangle}$ as follows.  
\[
0 \to R(-5)^6 \xrightarrow{
\begin{pmatrix}
x_5 & x_6 & 0 & 0 & 0 & 0 \\
\vdots & \vdots & \vdots & \vdots & \vdots & \vdots \\
0 & 0 & 0 & 0 & x_1 & x_2 
\end{pmatrix}
} R(-4)^{15} \xrightarrow{
\begin{pmatrix}
 -x_4 & \cdots & 0 \\
 \vdots & \ddots & \vdots \\
 0 & \cdots & x_4
\end{pmatrix}
} R(-3)^{10} \xrightarrow{
(x_1x_2x_3 ~ \cdots ~ x_3x_5x_6)
} R \to 0.\]

\begin{table}[h]
    \centering
    \begin{tabular}{|c|c|c|c|c|}
        \hline
        & 0 & 1 & 2 & 3  \\ \hline
        Total & 1 & 10& 15 & 6  \\ \hline
        0 & 1 & 0 & 0 & 0  \\ \hline
        1& 0 & 0 & 0 & 0  \\ \hline
        2 & 0 & 10 & 15 & 6  \\ \hline    
    \end{tabular}
    \caption{Betti table of   $I_{\langle 3\rangle}$ }
    \label{betti table 1}
\end{table}
We can see from the above Betti table that $\beta_{i,i+j} =0 $ for $j \neq 2$ and for all $1 \leq i \leq 3$. Therefore $I_{\langle 3\rangle}$ has $3$-linear resolution.
 Now Consider
  \begin{eqnarray*}
      I_{\langle 4\rangle}
      &=& \mathfrak{m}I_{\langle 3\rangle}+(x_1x_2x_4x_7)\\
      &=&(x_1^2 x_2 x_3, x_1 x_2^2 x_3, x_1 x_2 x_3^2, x_1 x_2 x_3 x_4, x_2^2 x_3 x_4, x_2 x_3^2 x_4, x_2 x_3 x_4^2, x_1^2 x_3 x_5, x_1 x_2 x_3 x_5, x_1 x_3^2 x_5, x_1^2 x_4 x_5, x_1 x_2 x_4 x_5, 
      \\ 
      &&
      x_2^2 x_4 x_5,
     x_1 x_3 x_4 x_5, x_2 x_3 x_4 x_5, x_1 x_4^2 x_5, x_2 x_4^2 x_5, x_1 x_3 x_5^2, x_1 x_4 x_5^2, x_2 x_4 x_5^2, x_1^2 x_2 x_6, x_1 x_2^2 x_6, x_1 x_2 x_3 x_6, x_1^2 x_4 x_6,
     \\ &&
     x_1 x_2 x_4 x_6,
     x_1 x_3 x_4 x_6,
     x_2 x_3 x_4 x_6, x_3^2 x_4 x_6, x_1 x_4^2 x_6, x_3 x_4^2 x_6, x_1 x_2 x_5 x_6, x_2^2 x_5 x_6, x_1 x_3 x_5 x_6, x_2 x_3 x_5 x_6, x_3^2 x_5 x_6, \\
     &&
     x_1 x_4 x_5 x_6, x_2 x_4 x_5 x_6, x_3 x_4 x_5 x_6, x_2 x_5^2 x_6, x_3 x_5^2 x_6, x_1 x_2 x_6^2, x_1 x_4 x_6^2, x_3 x_4 x_6^2, x_2 x_5 x_6^2, x_3 x_5 x_6^2, x_1 x_2 x_3 x_7,  x_1 x_2 x_4 x_7,
     \\&&
     x_2 x_3 x_4 x_7, x_1 x_3 x_5 x_7, x_1 x_4 x_5 x_7, 
      x_2 x_4 x_5 x_7,
x_1 x_2 x_6 x_7, x_1 x_4 x_6 x_7, x_3 x_4 x_6 x_7, x_2 x_5 x_6 x_7, x_3 x_5 x_6 x_7).
 \end{eqnarray*}

Again using Macaulay2, we see that  $I_{\langle 4\rangle}$ has linear resolution given by 
 \[
\begin{aligned}
0 &\to R(-10)^{10} \xrightarrow{
\begin{pmatrix}
x_7 & \cdots & 0 \\
\vdots & \ddots & \vdots \\
0 & \cdots & x_1
\end{pmatrix}
} R(-9)^{70} \xrightarrow{
\begin{pmatrix}
-x_6 & \cdots & 0 \\
\vdots & \ddots & \vdots \\
0 & \cdots & x_2
\end{pmatrix}
} R(-8)^{210} \xrightarrow{
\begin{pmatrix}
x_5 & \cdots & 0 \\
\vdots & \ddots & \vdots \\
0 & \cdots & x_3
\end{pmatrix}
} R(-7)^{351} \\
&\xrightarrow{
\begin{pmatrix}
-x_4 & \cdots & 0 \\
\vdots & \ddots & \vdots \\
0 & \cdots & x_4
\end{pmatrix}
} R(-6)^{353} \xrightarrow{
\begin{pmatrix}
x_3 & \cdots & 0 \\
\vdots & \ddots & \vdots \\
0 & \cdots & x_5
\end{pmatrix}
} R(-5)^{207} \xrightarrow{
\begin{pmatrix}
-x_2 & \cdots & 0 \\
\vdots & \ddots & \vdots \\
0 & \cdots & x_6
\end{pmatrix}
} R(-4)^{56} \\
&\xrightarrow{
\begin{pmatrix}
x_1^2x_2x_3 \quad \cdots \quad x_3x_5x_6x_7
\end{pmatrix}
} R \to 0.
\end{aligned}
\]

 \begin{table}[h]
    \centering
    \begin{tabular}{|c|c|c|c|c|c|c|c|c|c}
        \hline
        & 0 & 1 & 2 & 3 &4 &5 &6 & 7  \\ \hline
        Total & 1 & 56 & 207 & 353 & 351 & 210 & 70 & 10  \\ \hline
        0 & 1 & 0 & 0 & 0  & 0 & 0  & 0 & 0 \\ \hline
        1& 0 & 0 & 0 & 0 & 0 & 0 & 0 & 0 \\ \hline
        2 & 0 & 0 & 0 & 0 & 0 & 0 & 0 & 0  \\ \hline
        3 & 0 & 56 & 207 & 353 & 351 & 210 & 70 & 10  \\ \hline
          \end{tabular}
    \caption{Betti table of $I_{\langle 4\rangle}$}
    \label{betti table 2}
\end{table}
 From the betti table, we have  $\beta_{i,i+j} =0 $ for $j \neq 3$ and for all $1 \leq i \leq 7$. Therefore $I_{\langle 4\rangle}$ has $4$-linear resolution. For $j\geq 5,$ 
 $I_{\langle j\rangle}=\mathfrak{m}I_{\langle j-1\rangle}$ have linear resolutions by a well known result, see \cite[Lemma 8.2.10]{MR2724673}. Therefore $I$ is componentwise linear.
 
Now we argue that $I$
 does not have linear quotients. 
By a result of Jahan and Zheng \cite[Theorem 2.7]{MR2557882} linear quotients implies componentwise linear quotients. So, it is enough to show that $I$ does not have componentwise linear quotients. For that purpose, consider $I_{\langle 3\rangle}.$ Suppose, if possible,  $I_{\langle 3\rangle}\subseteq S$ has linear quotients. Since the property of having linear quotients is independent of the characterstic of the field, $I_{\langle 3\rangle}\subseteq S$ has linear quotients even if $\mathrm{char}K=2.$ This implies that $I_{\langle 3\rangle}\subseteq S$ has linear resolution when $\mathrm{char}K=2.$  However, the Betti table of $I_{\langle 3\rangle}\subseteq S$, as below, contradicts it. Therefore,  $I_{\langle 3\rangle}\subseteq S$ does not have linear quotients. 
 \begin{table}[h]
    \centering
    \begin{tabular}{|c|c|c|c|c|c|}
        \hline
        & 0 & 1 & 2 & 3 & 4 \\ \hline
        Total & 1 & 10& 15 & 7 & 1  \\ \hline
        0 & 1 & 0 & 0 & 0 & 0 \\ \hline
        1& 0 & 0 & 0 & 0 & 0 \\ \hline
        2 & 0 & 10 & 15 & 6  & 1 \\ \hline
        3 & 0 & 0 & 0 & 1 & 0 \\ \hline
       
    \end{tabular}
    \caption{Betti table of $I_{\langle 3\rangle}$ when 
    $\mathrm{char}K = 2$}
    \label{betti table 3}
\end{table}

\end{example}

\section{Preparation for Proof}\label{Lemma}
In this section, we find the generators of some colon ideals that are relevant for our main proof subsequently. For this section, let $u_1$ and $u_2$ be the squarefree monomials with $\mathrm{deg}(u_1) = d$ and $\mathrm{deg}(u_2) = d+e$ with $d,e > 0$ such that $u_1$ does not divide $u_2.$
 \begin{lemma}\label{sfm 1}
For $ k\geq 1$, we have $(\mathfrak{m}^{k}u_1: u_2)\subseteq(u_1 :u_2)$ and equality holds if $1\leq k < e+1.$
\end{lemma}

\begin{proof}
Suppose a monomial $v \in (\mathfrak{m}^{k}u_1:u_2)$. Then
$vu_2= wu_1 ~\text{for some} ~  w \in \mathfrak{m}^{k}.$
Then $$v=\frac{wu_1}{u_2}= \frac{w \gcd(u_1,u_2)(u_1:u_2)}{\gcd(u_1,u_2)(u_2:u_1)}= \frac{w}{(u_2:u_1)}  (u_1:u_2).$$
Since $v$ is a monomial,  $(u_2:u_1)$ must divide $w$. Hence, we have $v \in (u_1:u_2)$. We conclude that $(m^{k}u_1:u_2) \subseteq (u_1:u_2)$.

Now suppose $1 \leq k < e+1$. We will show that $(u_1:u_2) \subseteq (\mathfrak{m}^{k} u_1:u_2)$ by induction. For $k=1$, we choose $x_t\in supp(u_2)\setminus supp(u_1)$. Such an element exists because $\mathrm{deg}(u_2:u_1)\geq 1$. Now $x_tu_1 \in  \mathfrak{m}u_1$ and
 $$(x_tu_1:u_2) = \frac{x_t u_1}{\gcd(x_tu_1,u_2)}.$$
 Since $x_t \notin supp(u_1)$ , by using Fact \ref{fact 2.1} \eqref{1}, we have $\gcd(x_tu_1,u_2)= \gcd(x_t,u_2)\gcd(u_1,u_2)= x_t \gcd(u_1,u_2)$.
 Therefore $(x_tu_1:u_2)= \frac{x_tu_1}{x_t \gcd(u_1,u_2)}=(u_1:u_2)$.
 Hence, for $k=1$, we have $(u_1:u_2) \subseteq (\mathfrak{m}u_1:u_2)$.
 Now suppose $1< k < e+1$ and by induction hypothesis $(\mathfrak{m}^{k-1}u_1:u_2)= (u_1:u_2).$ Suppose $G(\mathfrak{m}^{k-1}u_1) = \{w_1, \cdots , w_r\}$, then
$$G(\mathfrak{m}^{k-1}u_1:u_2) = \left(\frac{w_1}{\gcd(w_1,u_2)}, \cdots, \frac{w_r}{\gcd(w_r,u_2)}\right).$$ 
By induction hypothesis, there exists a $j \in \{1,2, \cdots, r\}$ such that $$(w_j:u_2)=\frac{w_j}{\gcd(w_j,u_2)}= (u_1:u_2).$$ On the other hand, $\mathrm{supp}(u_2)\setminus \mathrm{supp}(w_j)\neq \emptyset$ as $u_2$ is squarefree and $\mathrm{deg}(u_2) =d+e> d+k-1=\mathrm{deg} (w_j)$. Let
$x_t\in \mathrm{supp}(u_2)\setminus \mathrm{supp}(w_j)$. Then  $(x_tw_j:u_2)=(w_j:u_2)=(u_1:u_2)$. 
Hence, $(\mathfrak{m}^ku_1:u_2)=(u_1:u_2).$
\end{proof}
\begin{lemma}\label{sfm 2*}
  We have    $\gcd((u_2:u_1),u_1)=1$ and $(u_2:u_1)$ is nonlinear with $\mathrm{deg}(u_2:u_1) \geq e+1.$
\end{lemma}
   \begin{proof}
 Suppose $x$ is a common factor of $(u_2:u_1)$ and $u_1$. Then $x^2$ divides $u_2=(u_2:u_1)\gcd(u_2,u_1)$ which is a contradiction to the fact that $u_2$ is squarefree. Now, we have $\mathrm{deg} \gcd(u_1, u_2)=\mathrm{deg} u_{1}-\mathrm{deg} (u_1: u_2)\leq d-1$. On the other hand,  
$(u_2:u_1)= \frac{u_2}{\gcd(u_2, u_1)}$ implies 
\begin{eqnarray*}
    \mathrm{deg} (u_2:u_1)&=&\mathrm{deg} u_2-\mathrm{deg} \gcd(u_2, u_1)\\
    &\geq& d+e-(d-1)= e+1 > 1.
   \end{eqnarray*}
Hence, $(u_2:u_1)$ is non-linear.

\end{proof}
\begin{lemma}\label{sfm 2}
Suppose $I=(u_1,u_2)$ does not have linear quotients. Then $\left(u_2 : x_{i_1}\cdots x_{i_e}u_1\right)$ is not a linear form for any choice of $1\leq i_1, \cdots, i_e \leq n.$ 
\end{lemma}
\begin{proof} We will prove by induction on $e= \mathrm{deg}(u_2)- \mathrm{deg}(u_1)$. Suppose $e=1$ and $I = \left(u_1,u_2\right)$ with $\mathrm{deg}(u_1)= d$, $\mathrm{deg}(u_2)= d+1$ does not have linear quotients which implies that $(u_1:u_2)$ and $(u_2:u_1)$ are not linear forms. Now for any $x_j$ with  $1\leq j\leq n,$

\begin{eqnarray*}
    (u_2:x_ju_1) = \frac{u_2}{\gcd(u_2,x_ju_1)}&=&
    \begin{cases}
    \frac{u_2}{\gcd(u_2,u_1) \gcd(u_2,x_j)}  &\text{if}~ x_j \notin \mathrm{supp}(u_1)  \\
    \frac{u_2}{\gcd(u_2,u_1)}  &\text{if}~ x_j \in \mathrm{supp}(u_1)  \\
    \end{cases}\\
& =& 
\begin{cases}
   \frac{(u_2:u_1)}{x_j}  & \text { if } x_j \in \mathrm{supp} (u_2) \setminus \mathrm{supp}(u_1)\\
       
       (u_2:u_1) & \text{ otherwise. } 
    \end{cases}\\
\end{eqnarray*}



By assumption we know $(u_2:u_1)$ is not a linear form.
If possible, $(u_2:u_1)/ x_j$  is a linear form, then $\mathrm{deg}(u_2:u_1) =2$ and $
\mathrm{deg}(\gcd(u_2,u_1)) =  \mathrm{deg}(u_2)-\mathrm{deg} (u_2:u_1)=d+1-2 = d-1$. This implies that  $\mathrm{deg} (u_1:u_2)=\mathrm{deg} u_1-\mathrm{deg}(\gcd(u_2,u_1))=1$  which is a contradiction to our assumption. Therefore, $(u_2:x_ju_1)$ is not a linear form. 


Now  assume that $e>1$ and the result holds for $e-1$. Suppose $I = \left(u_1,u_2\right)$ where $\mathrm{deg}(u_1)= d$, $\mathrm{deg}(u_2)= d+e$ and does not have linear quotients. 
Let $1\leq i_1,i_2, \cdots, i_e \leq n$ be an arbitrary choice of indices. We will show that $(u_2: x_{i_1} \cdots x_{i_e}u_1)$ is not a linear form. If  $\{ x_{i_1}, \cdots, x_{i_e}\} \subseteq \mathrm{supp} (u_1)$, then 
$$(u_2: x_{i_1}  \cdots x_{i_e}u_1)= \frac{u_2}{\gcd(u_2, x_{i_1}  \cdots x_{i_{e-1}}x_{i_e}u_1)}= \frac{u_2}{\gcd(u_2,u_1)}= (u_2:u_1)$$
 is not a linear form by assumption. 

Now suppose $\{ x_{i_1}, \cdots, x_{i_e}\} \nsubseteq \mathrm{supp} (u_1)$. 
Without loss of generality, we may assume that $x_{i_e} \notin $ $\mathrm{supp}(u_1)$ then $u_1'= x_{i_e}u_1$ is a squarefree monomial. Define $I' = \left(u_1',u_2\right)$. Then $\mathrm{deg}(u_1')= d+1=d'$ and $\mathrm{deg}(u_2)= d+e = d'+(e-1)$. It follows from the following claim that  $I'$ does not have linear quotient. Then by induction hypothesis, we know
$(u_2: x_{i_1}  \cdots x_{i_{e-1}}u_1')=(u_2: x_{i_1} \cdots x_{i_e}u_1)$ is not a linear form. 
\begin{claim}
    $(u_1':u_2)$ and $(u_2: u_1')$ are not  linear forms.
\end{claim}
  \begin{proof}[Proof of the Claim]
    Since $x_{i_e} \notin  \mathrm{supp}(u_1) \implies \gcd(x_{i_{e}},u_1) = 1$. So $\gcd(x_{i_{e}}u_1,u_2)=\gcd(x_{i_{e}},u_2)\gcd(u_1,u_2).$ Therefore, 
\begin{eqnarray*}
  (u_1':u_2)= (x_{i_{e}}u_1:u_2)=\frac {x_{i_{e}}u_1}{\gcd(x_{i_{e}}u_1,u_2)}&=&\frac {x_{i_{e}}u_1}{\gcd(x_{i_{e}},u_2)\gcd(u_1,u_2)} \\
   &=& \begin{cases}
   {(u_1:u_2)x_{i_e}} & \text { if } x_{i_e} \notin \mathrm{supp} (u_2) \\
       
       (u_1:u_2) & \text{ otherwise.} 
         \end{cases}
\end{eqnarray*}
Hence $(u_1':u_2)$ is not a linear form. Next, we consider 
\begin{eqnarray*}
    (u_2:u_1')= (u_2: x_{i_{e}}u_1)=\frac{u_2}{\gcd(u_2, x_{i_{e}}u_1)}&=& \frac {u_2}{\gcd(u_2,x_{i_{e}})\gcd(u_2,u_1)}\\
     &=& \begin{cases}
   {\frac{(u_2:u_1)}{x_{i_e}}} & \text { if } x_{i_e} \in \mathrm{supp} (u_2) \\    (u_2:u_1) & \text{ otherwise. } 
         \end{cases}\\
\end{eqnarray*}
By assumption, we have $(u_2:u_1)$ is not a linear form. Moreover, $(u_1:u_2)$ is not a  linear form which implies 
$\mathrm{deg} \left(\gcd(u_1,u_2)\right)\leq d-2.$ This implies $\mathrm{deg} \left(\frac{(u_2:u_1)}{x_{i_e}}\right)=\mathrm{deg} (u_2:u_1)-1=\mathrm{deg} u_2-\mathrm{deg} (\gcd(u_1,u_2))-1\geq d+e-(d-2)-1=e+1\geq 2$, i.e., $\left(\frac{(u_2:u_1)}{x_{i_e}}\right)$ is not a linear form. Hence $(u_2: u_1')$ is not a linear form.
\end{proof}
This completes the proof of  lemma.
\end{proof}

We end the section with the following example in support of the above lemmas. 
\begin{example}
   Let $I=(u_1,u_2) \subseteq  K[x_1,x_2,x_3,x_4,x_5,x_6]$ be a squarefree monomial ideal generated  by $u_1= x_1x_2x_3x_4$ and $u_2= x_1x_2x_3x_5x_6$. 
   Here $\mathfrak{m} = (x_1,x_2,x_3,x_4,x_5,x_6) \subseteq S$. Then, by Macaulay2, $(\mathfrak{m}u_1:u_2)=(x_4)=(\mathfrak{m}^2u_1:u_2)$ which is same as $(u_1:u_2)$. However, $(\mathfrak{m}^3u_1:u_2) \subsetneq (x_4).$    
\end{example}

\section{The main result}\label{Theorem}
In this section we prove our main result by induction on the number of generators of $I$. The base case is when  $I=(u_1,u_2)$ which is considered in Theorem \ref{sfmt 1} followed by the general case in Theorem \ref{sfmt 2}.  

\begin{theorem}\label{sfmt 1}
Let $I$ be a squarefree monomial ideal of $S$ minimally generated by $\{u_1,u_2\}$ with $\mathrm{deg}(u_1) = d$ and $\mathrm{deg}(u_2)= d+e $ where $e > 0.$ Suppose $I$ has componentwise linear quotients. Then $I$ has linear quotients.
\end{theorem}
\begin{proof}
  Suppose $I$ has componentwise linear quotients, then $I_{\langle d+e \rangle}$ has linear quotients. We have $$G(I_{\langle d+e \rangle})= G(\mathfrak{m}^e u_1) \cup \{u_2\}.$$ 
Suppose, if possible, $I$ does not have linear quotients. Then $(u_1:u_2)$ and  $(u_2:u_1)$ are not linear forms. We show that $I_{\langle d+e \rangle}$ does not have an admissible order which is a contradiction. For that purpose, let $\sigma=\{ \sigma_1,\cdots,\sigma_{\mu(\Gamma)}\}$ be an arbitrary order of the minimal generating set, say $\Gamma$ of $I_{\langle d+e \rangle}.$ Note that $u_2\in\Gamma$ and $\Gamma\setminus \{u_2\}=G(\mathfrak{m}^e u_1).$ Let $\sigma_r=u_2$ for some $1\leq r\leq \mu(\Gamma).$ 

\textbf{Case 1:} Suppose $r>1$, i.e., in $\sigma$, at least one element of $G(\mathfrak{m}^e u_1)$ appears as $\sigma_k$ with $k <r$. From Lemma \ref{sfm 1}, it follows that for any $\sigma_k \in G(\mathfrak{m}^{e} u_1)$, we have that $(\sigma_k :u_2)$ is a multiple of $(u_1:u_2)$ which is not a linear form. Therefore, the ideal $((\sigma_1,\ldots,\sigma_{r-1}):\sigma_r=u_2)$ is non-linear. Hence $\sigma$ is not an admissible order for $I_{\langle d+e\rangle}.$

\textbf{Case 2:} Suppose $r=1$, i.e., in $\sigma$, all the elements of $G(\mathfrak{m}^e u_1)$ appear as $\sigma_k$ with $k >r$. Then by Lemma \ref{sfm 2}, 
  $(\sigma_1:\sigma_2)= (u_2: \sigma_2)$ is not a linear form. 
Therefore, $\sigma$ is not an admissible order for this case too. 
This completes the proof. 
\end{proof}
\begin{example}
     Let $I=(u_1,u_2)\subseteq k[x_1,\cdots,x_7]$ be a squarefree monomial ideal generated by $$u_1= x_1x_2x_3x_4 ~~\text{and}~~ u_2= x_1x_2x_5x_6x_7.$$
Then $(u_1:u_2)= x_3x_4$ and $(u_2:u_1)= x_5x_6x_7$ are not linear forms. Therefore,  $I$ does not have linear quotients. Now we will show that 
     $I$ does not have componentwise linear quotients.
     Note that $I_{\langle 1\rangle} = I_{\langle 2\rangle}= I_{\langle 3\rangle}= (0)$ and $I_{\langle 4\rangle}= (x_1x_2x_3x_4) ~~\text{ have linear quotients trivially.}$ We have
      $$I_{\langle 5\rangle} =  \mathfrak{m} u_1+ (u_2).$$ Since $I_{\langle 4\rangle}$ has linear quotients. This follows from Fact \ref{fact 2.1} \eqref{3} that  $\mathfrak{m} u_1$ has linear quotients. Let $\sigma=\{\sigma_1,\cdots,\sigma_{\mu(\Gamma)}\}$ be an arbitrary order of the minimal generating set, say $\Gamma$ of $I_{\langle 5 \rangle}.$
    
     \textbf{Order 1 :} Suppose all elements of $\mathfrak{m} u_1$ in $\sigma$ appears after $u_2$. Then for any generator $x_iu_1 \in  \mathfrak{m} u_1$, we have $$(u_2: x_iu_1)= x_5x_6x_7 ~~\text{or}~~ x_5x_6 ~~\text{or}~~ x_5x_7 ~~\text{or}~~ x_6x_7$$
   which is not a linear form for any $1\leq i \leq 7$. Hence, $\sigma$ is not an admissible order.

     \textbf{Order 2:} Suppose  there exist an element $\sigma_k$ of $\mathfrak{m}u_1$ which appears before $u_2$ in $\sigma$.
     Let  $u_2= \sigma_r $ where $1 < r \leq \mu(\Gamma)$. Then \begin{equation}\label{generators}
  G((\sigma_1,~\cdots,~ \sigma_k,~\cdots~,\sigma_{r-1}):\sigma_r) \subseteq \{(\sigma_1:\sigma_r),~\cdots,~(\sigma_{r-1}:\sigma_r)\} 
\end{equation} 
and by Lemma \ref{sfm 1}, we have $$(\sigma_i:\sigma_r) = M_i(u_1:u_2) =  M_i(x_3x_4) ~~\text{for some monomial} ~~ M_i ~ \text{for all}~ 1 \leq i \leq r-1
.$$ 
 This implies $(\sigma_i:\sigma_r)$ is nonlinear for all $1 \leq i \leq r-1$. Then the ideal  $((\sigma_1, \cdots, \sigma_k, \cdots \sigma_{r-1}):\sigma_r)$  is non-linear. Hence, $\sigma$ is not an admissible order.
 
Therefore, there does not exist any admissible order for $I_{\langle 5 \rangle}$. In other words, $I_{\langle 5 \rangle}$ does not have linear quotients. We conclude that $I$ does not have componentwise linear quotients.
\end{example}

We now state and prove the main result of this paper. 
\begin{theorem}\label{sfmt 2}
Let $I$ be a squarefree monomial ideal of $S$ minimally generated by 
$\{u_0,u_1,\cdots,u_m\}$ where $\mathrm{deg}(u_0)=d,~~ \mathrm{deg}(u_1)= d+k_1,~~ \cdots,~~ \mathrm{deg}(u_m)=d+k_1\cdots +k_m ~ \text{and}~ k_i>0$ for all $1 \leq i \leq m$.
If $I$ has componentwise linear quotients, then $I$ has linear quotients.
\end{theorem}
\begin{proof} We will prove this by induction on the minimal number of generators of $I$.
For $m=0$, $I= (u_0)$ where degree$(u_0)=d$. So the result holds trivially. The result for $m=1$ follows from Theorem \ref{sfmt 1}.

Now suppose that $m \geq 2$ and the ideal $I=(u_0,\cdots,u_m)$ has componentwise linear quotients. Assume that the result holds for a squarefree monomial ideal generated by $m$ elements of distinct degrees. Let $I^\prime =(u_0,\cdots,u_{m-1})$.  Since $I$ has componentwise linear quotients, the same is true for $I^\prime$. To see this, note that for $j\leq \mathrm{deg}(u_{m-1})$, $I^\prime_{\langle j \rangle}=I_{\langle j \rangle}$ has linear quotients. Further, for $j>\mathrm{deg}(u_{m-1})$, we have $I'_{\langle j \rangle} =\mathfrak{m}I'_{\langle j-1 \rangle}.$ Since $I'_{\langle \mathrm{deg} (u_{m-1} )\rangle}$ has linear quotients, applying  Fact \ref{fact 2.1}\eqref{3}, we get that $I'_{\langle j \rangle}$ has linear quotients for $j=\mathrm{deg} (u_{m-1})+1.$ Similarly by repeated application of Fact \ref{fact 2.1}\eqref{3}, we obtain that $I'_{\langle j \rangle}$ has linear quotients for all $j\geq \mathrm{deg} (u_{m-1})+1.$  
Hence, by the induction hypothesis, $I^\prime$ has linear quotients. 
By \cite[Lemma 2.1]{MR2557882}, there exists a degree-increasing admissible order  of generators of $I^\prime$. So, we have that 
\begin{equation}\label{s1}
((u_0,u_1, \cdots, u_{i-1}):u_i) ~~\text{ is generated by linear forms for  any}~~  1 \leq i \leq m-1. 
\end{equation}
We will prove that $I=I^\prime+(u_m)$ has linear quotients for which it is enough to show that $((u_0, \cdots, u_{m-1}):u_m)$ has linear generators.
We prove this by contradiction. Now, suppose that $\left((u_0, \cdots, u_{m-1}):u_m\right )$ does not have linear generators. 
Note that 
\begin{equation}\label{generators 2}
  G((u_0,~\cdots,~ u_{m-1}):u_m) \subseteq \{(u_0:u_m),~(u_1:u_m),~\cdots,~(u_{m-1}:u_m)\}.  
\end{equation}  We choose the smallest $0\leq i_0\leq m-1$, such that $(u_{i_0}:u_m)$ is part of the minimal generating set of $((u_0, \cdots, u_{m-1}):u_m)$ and is not a  linear form which means that 
\begin{enumerate}[(i)]
    \item $(u_{i_0}:u_m)$ is not a multiple of $(u_k:u_m)$ for any $k \in \{0,~ \cdots,~m-1\},~k\neq i_0$.
    \item For $k<i_0, (u_k:u_m)$ is either linear or is not a part of minimal generating set of $((u_0, \cdots, u_{m-1}):u_m)$.
\end{enumerate}

Now we consider the ideal $I_{\langle{d+k_1+k_2+ \cdots +k_m}\rangle}$ generated by the monomials  $$G(\mathfrak{m}^{k_1+\cdots+k_m}u_0)\cup  
G(\mathfrak{m}^{k_2+k_3+\cdots+k_m}u_1)~\cup \ldots\cup G(\mathfrak{m}^{k_m}u_{m-1})\cup \{u_m\}.$$ Since $I$ has componentwise linear quotients, we have that $I_{\langle{d+k_1+k_2+ \cdots +k_m}\rangle}$ has linear quotients. However, we will now show that $I_{\langle{d+k_1+k_2+ \cdots +k_m}\rangle}$ does not have an admissible order which is a contradiction. For that purpose, let $\sigma: \sigma_1,\cdots,\sigma_{\mu(\Gamma)}$ be an arbitrary order of the minimal generating set, say $\Gamma$, of  $I_{\langle{d+k_1+k_2+ \cdots +k_m \rangle}}$. By this, we mean that $\Gamma=\{\sigma_1,\cdots,\sigma_{\mu(\Gamma)}\}.$ 
Note that $u_m\in \Gamma$. Let $\alpha_j = \mathrm{deg}(u_m)-\mathrm{deg}(u_j)$ for all $j$. We have, $G(\mathfrak{m}^{\alpha_j} u_j)\cap \Gamma \neq \phi$ for all $0\leq j\leq m-1$. Suppose $\sigma_r=u_m$ for some $1\leq r\leq \mu(\Gamma).$  We show that 
$\sigma$ is not an admissible order. Let
$$ A= \{s \geq i_0 ~~| ~~(u_{s}:u_m)= (u_{i_0}:u_m)\}.$$ 
 First, we prove the following claims.
\begin{claim}\label{Claim 5-new}Let $\sigma_p\in \mathfrak{m}^{\alpha_{s}}u_{s}$ where $s\in A$. Then $(u_m:\sigma_p)$ is non-linear and
  $\mathrm{supp}(u_m: \sigma_p) \subseteq \mathrm{supp}(u_m:u_s)$. 
\end{claim}
 \begin{proof}
Since we have $(u_s:u_m)=(u_{i_0} :u_m)$ which is non-linear and by  Lemma \ref{sfm 2*}, we have $(u_m:u_s)$ is non-linear. Therefore,  the ideal $(u_s,u_m) $ does not have linear quotients.
Then by  Lemma \ref{sfm 2}, $(u_m:\sigma_p)$ is non-linear. Since $\sigma_p \in m^{\alpha_s}u_s$, we can write $\sigma_p= M_1M_2u_s$ where $M_1$ and $M_2$ are some monomials such that $\mathrm{supp}(M_1) \subseteq \mathrm{supp}(u_s)$ and $\gcd(M_2,u_s)=1$.
We write
 $$(u_m:\sigma_p)= \frac{u_m}{\gcd(u_m, M_1M_2u_s)}.$$
 Since $u_m$ is square free, we have $\gcd(u_m, M_1 M_2u_s)= \gcd(u_m, M_2u_s)= \gcd(u_m,u_s) \gcd(u_m,M_2)$ by Fact \ref{fact 2.1}\eqref{1}.
 Now $\mathrm{supp}(u_m:\sigma_p)\subseteq \mathrm{supp}(u_m:u_s)$ since  $$(u_m:\sigma_p)= \frac{u_m}{\gcd(u_m,u_s) \gcd(u_m,M_2)} = \frac{(u_m:u_s)}{\gcd(u_m,M_2)}.$$
\end{proof} 
\begin{claim}\label{claim-9}
 Let $\sigma_p=M u_{s}$ where $s \in A$ and   $\mathrm{supp}(M) \subseteq \mathrm{supp}(u_m) $. Then $(\sigma_p :u_m)$ is not generated by a linear term $(\sigma_t:u_m)$ for any $\sigma_t \in \Gamma$.
\end{claim}
\begin{proof}
Let $\sigma_t \in \mathfrak{m}^{\alpha_{s'}}u_{s'}$ such that $(\sigma_t:u_m)$ is linear. 
By Lemma \ref{sfm 1}, we have $
 (\sigma_p:u_m)$ is a multiple of $(u_s:u_m)=(u_{i_0}:u_m)$ which is non-linear and
 $$(\sigma_p:u_m)= \frac{M u_s}{\gcd(Mu_{s}, u_m)}.$$

Now we write $M= M_1 M_2$ such that $\mathrm{supp}(M_1) \subseteq \mathrm{supp}(u_s)$ and $\gcd(M_2,u_s)=1$.
 Since $u_m$ is square-free, we have $\gcd( M_1 M_2u_s,u_m)= \gcd( M_2u_s,u_m)= \gcd(u_s,u_m) \gcd(M_2,u_m)$ by using Fact \ref{fact 2.1} \eqref{1}.
 Now we have  $$(\sigma_p:u_m)= \frac{M_1 M_2u_s}{\gcd(u_s,u_m) \gcd(M_2,u_m)} = \frac{M_1 M_2(u_s:u_m)}{\gcd(M_2,u_m)}= \frac{M_1M_2(u_{i_0}:u_m)}{\sqrt{M_2}}.$$
 Therefore we have, $$(\sigma_p:u_m)=M' (u_{i_0}:u_m)~~\text{where}~~\mathrm{supp}(M')= \mathrm{supp}\Big(M_1M_2/{\sqrt{ M_2})} \subseteq \mathrm{supp}(M) \subseteq \mathrm{supp}(u_m).$$

 Since $(\sigma_t:u_m)$ is linear, by Lemma \ref{sfm 1}, we have  $(\sigma_t:u_m)=(u_{s'}:u_m)$. 
If it generates $(\sigma_p:u_m)$ then 
 $$(\sigma_p:u_m)= M'(u_{i_0}:u_m)= T (u_{s'}:u_m) ~~\text{for some monomial}~~ ~~ T. $$ 
Now since $\mathrm{supp}(M') \subseteq \mathrm{supp}(u_m)$, $(u_{s'}:u_m)$ does not divide $M'$. So, $(u_{s'}:u_m)$ must divide $(u_{i_0}:u_m)$ which is part of the minimal generating set of $((u_0,u_1,\cdots,u_{m-1}):u_m).$ This gives 
 $(u_{s'}:u_m)=(u_{i_0}:u_m)$ which is a contradiction as  $(u_{i_0}:u_m)$ is nonlinear.  
\end{proof}
\begin{claim}\label{Claim 6(a)}
    Let   $\sigma_p = M u_s $ where $s \in A$ and $\mathrm{supp}(M) \subseteq \mathrm{supp}(u_m) \cup \mathrm{supp}(u_{i_0}) $. Suppose $\sigma_t \in \mathfrak{m}^{\alpha_{s'}} u_{s'}$ such that $s' \notin A$. Then $(\sigma_t: \sigma_p)$ does not generate $(u_m: \sigma_p)$.
 \end{claim}
 \begin{proof}
Since $s' \notin A$, either $s'<i_0$ or $s'>i_0$ with $(u_{s'}:u_m) \neq (u_{i_0}:u_m)$. In both cases, we have $(u_{s'}:u_m) \neq (u_{i_0}:u_m)$ and since $(u_{i_0}:u_m)$ is part of the minimal generating set, we get that $(u_{s'}:u_m)$ does not divide $(u_{i_0}:u_m)$. So there exists an $x_k \in \mathrm{supp}(u_{s'}) \setminus (\mathrm{supp}(u_{i_0}) \cup \mathrm{supp}(u_m))\subseteq \mathrm{supp}(\sigma_t)$. Since $(u_s:u_m)=(u_{i_0}:u_m)$, we  have that $\mathrm{supp}(\sigma_p)\subseteq \mathrm{supp}(M) \cup \mathrm{supp(u_s)} \subseteq \mathrm{supp}(u_{i_0}) \cup \mathrm{supp}(u_m).$  This implies $x_k \in \mathrm{supp}(\sigma_t:\sigma_p)\setminus \mathrm{supp}(u_m)$. Hence $(\sigma_t:\sigma_p)$ does not generate $(u_m:\sigma_p)$.
\end{proof}

Now we choose $x_t \in \mathrm{supp}(u_m)  $ and define \begin{equation}\label{s-2}\sigma_{p_r} = x_t^{\alpha_{i_0}} u_{i_0}.\end{equation}
Now, since $u_{i_0}\in I$, we have  $\sigma_{p_r} \in I$ and $\mathrm{deg}(\sigma_{p_r})= \alpha_{i_0} + \mathrm{deg}(u_{i_0}) = \mathrm{deg}(u_m)-\mathrm{deg}(u_{i_0})+\mathrm{deg}(u_{i_0})= \mathrm{deg}(u_{m})= d+k_1+..+k_m.$ Let $w\in \Gamma$ generates $\sigma_{p_r},$ but  $\mathrm{deg}(w)= \mathrm{deg}(\sigma_{p_r}),$ implies that $w=\sigma_{p_r}\in \Gamma$.

If any element $\sigma_p\in \Gamma$ of the form $M u_s$  where $s \in A $ and $\mathrm{supp}(M) \subseteq \mathrm{supp}(u_m)$ appears before $u_m$ in the given ordering $\sigma$, then the  quotient ideal $((\sigma_1,\cdots,\sigma_{p},\cdots,\sigma_{r-1}):u_m)$ is non-linear by Claim \ref{claim-9} which concludes that  $\sigma$ is not an admissible order for $I_{\langle d+k_1+\cdots+k_m \rangle}$ and we are done. So we may assume that any element $\sigma_p =M u_s \in \Gamma$ with $s \in A $ and $\mathrm{supp}(M) \subseteq \mathrm{supp}(u_m) $  appears after $u_m$ in the given ordering $\sigma$. In particular, $\sigma_{p_r}$  appears after $u_m$, i.e., $p_r>r.$  Now  we define $T=\mathop\cup\limits_{i\geq 0}T_i$, where $T_i$ are defined inductively as follows:  \begin{center}
$T_0=\{\sigma_{p_r}\} \text{ and }$ \\
$T_{i+1}=\{\sigma_t \in \Gamma|\text{ the monomial }(\sigma_t:\sigma') \text{ is linear and it divides the monomial }(u_m:\sigma') \text{ for some }\sigma'\in T_{i}\}$\end{center}
for all $i \geq 0$.

Note that $T\neq \phi.$
The reader may refer to Example \ref{admissible} at this point.
Now by using induction on $i$, we will show that every element of $T$ is of the form $Mu_s$ where $s \in A$ and $\mathrm{supp}(M) \subseteq \mathrm{supp}(u_m).$
For $i=0$, $T_0= \{\sigma_{p_r}\} $ which is of the given form by choice. Now assume that all elements of  $T_i$ are of the form $Mu_s$ with $s \in A$ and $\mathrm{supp}(M) \subseteq \mathrm{supp}(u_m)$. Suppose $\sigma_t \in T_{i+1}$. Then there exists a $\sigma' \in T_i$ such that $(\sigma_t:\sigma')$ is linear and it generates $(u_m:\sigma')$. By induction, we have $\sigma' = K u_s$ where $s\in A$ and $\mathrm{supp}(K) \subseteq \mathrm{supp}(u_m)$. Then by Claim \ref{Claim 6(a)}, we have that $\sigma_t \in \mathfrak{m}^{\alpha_{s'}} u_{s'}$ with $s' \in A$. Let $\sigma_t = P u_{s'}$. Now we show that $\mathrm{supp}(P) \subseteq \mathrm{supp}(u_m)$. Since $(\sigma_t:\sigma')$ is linear and it generates $(u_m:\sigma')$, we can write $$\sigma_t = \frac{(\sigma_t:\sigma') \sigma'}{(\sigma':\sigma_t)} = \frac{(\sigma_t:\sigma') Ku_s}{(\sigma':\sigma_t)}= Pu_{s'}.$$
This can be further written as 
$$ \sigma_t = \frac{(\sigma_t: \sigma')K \gcd(u_s,u_{s'}) (u_s:u_{s'})} {(\sigma':\sigma_t)} = P \gcd(u_{s'},u_s) (u_{s'}:u_s)$$
which gives $$ \frac{(\sigma_t: \sigma')K (u_s:u_{s'})} {(\sigma':\sigma_t)} = P  (u_{s'}:u_s)$$
So, we have $\mathrm{supp}(P) \subseteq \mathrm{supp}(\sigma_t:\sigma')\cup \mathrm{supp}(K)\cup \mathrm{supp}(u_s:u_{s'})\subseteq \mathrm{supp}(u_m) \cup \mathrm{supp}(u_s:u_{s'}) \subseteq \mathrm{supp}(u_m)$ where the last containment follows from the fact that $(u_s:u_m)=(u_{s'}:u_m)=(u_{i_0}:u_m)$.
Therefore we have $\mathrm{supp}(P) \subseteq \mathrm{supp}(u_m)$.

Now using Claim \ref{claim-9}, we may assume that every element of $T$ appears after $u_m$ in the ordering $\sigma$. Otherwise, if there exists an element of $T$, say $\sigma_k$,  that appears before $u_m$,   then the quotient ideal $((\sigma_1,\cdots,\sigma_{k},\cdots,\sigma_{r-1}):u_m))$ is non-linear and we are done.
Now we choose the smallest index $k_0$
in the given ordering $\sigma$ such that $\sigma_{k_0} \in T$. Let $\sigma_{k_0} \in T_{l}$ for some  $l \geq 0$. By Claim \ref{Claim 5-new}, we have $(u_m:\sigma_{k_0})$ is non-linear.
Now consider the quotient ideal $$((\sigma_1,\cdots,u_m,\cdots,\sigma_{p_k},\cdots,\sigma_{{k_0}-1}):\sigma_{k_0}).$$
Suppose, if possible, the above quotient ideal is linear, then there exists some $\sigma_t$ with $t<k_0$ such that $(\sigma_t : \sigma_{k_0})$ is linear and it generates $(u_m:\sigma_{k_0})$. This implies $\sigma_t \in T_{{l} +1 }\subseteq T$ which is a contradiction for the choice of the index $k_0$. Therefore, the above quotient ideal is non-linear. 

Hence, we conclude that
    $\sigma: \sigma_1,\ldots,\sigma_{\mu(\Gamma)}$ is not an admissible order. 
\end{proof}

    \begin{example}\label{admissible}
Let $S=k[x_1,\dots,x_7]$ be a polynomial ring and $I=(x_1x_2,x_1x_3x_4,x_4x_5x_6x_7)$ 
 be a squarefree monomial ideal with generators labelled as $u_1,u_2,u_3$ respectively and  have pairwise distinct degrees $2$, $3$ and $4$ respectively.
We have $(u_1):u_2=(x_2)$, while 
\[
(u_1,u_2):u_3=(x_1x_2,\ x_1x_3)
\]
is not generated by variables. So we have $u_{i_0}=u_1$ and $u_m=u_3$ with $(u_1:u_3)=x_1x_2$ (see the defining property of $u_{i_0}$ below \eqref{s1}). We choose $\sigma_{p_r}=x_5^2u_1=x_1x_2x_5^2$ as in \eqref{s-2} and let $\Gamma$ be the minimal
generating set of $I_{\langle4\rangle}$, so that $\Gamma\subseteq \mathfrak{m}^2 \cdot u_1\cup \mathfrak{m}\cdot u_2\cup\{u_3\}$. Then, $T_0=\{x_1x_2x_5^2\}$,  $(u_3:x_1x_2x_5^2)=(x_4x_6x_7)$ and 
\begin{equation*}
T_1=\{\sigma_t\in\Gamma \mid (\sigma_t:x_1x_2x_5^2)\ \text{is linear and it generates}\ (u_3:x_1x_2x_5^2)\}.    
\end{equation*}
First let $\sigma_t\in \mathfrak{m} \cdot u_2 \cap \Gamma$. Putting $u_2=x_1x_3x_4$, we get that the colon $(\sigma_t:x_1x_2x_5^2)$ is one of $(x_3x_4)$, $(x_3^2x_4)$,
$(x_3x_4^2)$, $(x_3x_4x_6)$ or $(x_3x_4x_7)$. These are neither linear nor do they generate $(x_4x_7)$. Next, let $\sigma_t\in\mathfrak{m}^2\cdot u_1\cap \Gamma$. If $(\sigma_t: x_1x_2x_5^2)$, is linear, then it is one of the following
$$(x_1x_2x_ix_5:x_1x_2x_5^2)=(x_i) ~\text{for} ~ 1 \leq i \leq 7, ~~i \neq 5.$$
The variables $x_1$, $x_2$ and $x_3$ do not divide $x_4x_6x_7$, while $x_4$, $x_6$ and $x_7$ do.
Therefore, $$T_1=\{x_1x_2x_4x_5,\ x_1x_2x_5x_6,\ x_1x_2x_5x_7\}.$$
Now we find $T_2=\displaystyle\bigcup_{\sigma'\in T_1}\{\sigma_t\in\Gamma \mid (\sigma_t:\sigma')\ \text{is linear and it generates }\ (u_3:\sigma')\}$.
 The elements of $T_1$ are of the
form \begin{equation}\label{s3}
\sigma'=x_1x_2x_ix_j, \text{ where } \{x_i,x_j\} \text{ is } \{x_4,x_5\}, ~\{x_5,x_6\} \text{ or } \{x_5,x_7\}.\end{equation}
For such $\sigma'$ we have $(u_3:\sigma')=x_6x_7$, $x_4x_7$ or $x_4x_6$ respectively.  We make an observation here. For that, we write $(u_3:\sigma')=x_kx_l$ where 
$\{x_k,x_l\}$ consists of the
two distinct variables from $\{x_4,x_5,x_6,x_7\}$. We have that for all possible choices of factors $x_i$ and $x_j$ of $\sigma'$, $\{x_k,x_l\}\cap\{x_i,x_j\}=\phi$. 
 
To find the elements
$\sigma_t\in T_2$ with $(\sigma_t:\sigma')$ linear and generating $(x_kx_l)$, we do the following steps.
\begin{enumerate}
\item[(1)]\label{ssss-1} Let $\sigma_t\in\mathfrak{m}. u_2 \cap \Gamma$. Then $x_3$, a factor of $u_2$, divides $\sigma_t$ but not $\sigma'$, so $x_3$ divides
$(\sigma_t:\sigma')$. Clearly, $x_3$ does not divide $(u_3:\sigma')$ as it is not a factor of $u_3$. So, $(\sigma_t:\sigma')$ does not generate $(u_3:\sigma')$ and thus $\sigma_t\notin T_2.$

\item[(2)]\label{ssss-2} Let $\sigma_t\in\mathfrak{m}^2u_1 \cap \Gamma$. In this case, $(\sigma_t:\sigma')$ is linear and generates $(x_kx_l)$ if and only if
 $\sigma_t$ is obtained from $\sigma'$ by replacing one of the variables $x_i$ or $x_j$ by one of the
variables $x_k$ or $x_l$. Hence each $\sigma'\in T_1$ contributes exactly four elements. We list them for each $\sigma'\in T_1$: 

\begin{itemize}
\item For $\sigma' = x_1x_2x_4x_5$, we have $(u_3:\sigma')=(x_6x_7)$, and we obtain
\[
(x_1x_2x_5x_6:\sigma')=(x_6),\ (x_1x_2x_5x_7:\sigma')=(x_7),\
(x_1x_2x_4x_6:\sigma')=(x_6),\ (x_1x_2x_4x_7:\sigma')=(x_7).
\]
\item For $\sigma'=x_1x_2x_5x_6$,  $(u_3:\sigma')=(x_4x_7)$, and we obtain
\[
(x_1x_2x_4x_6:\sigma')=(x_4),\ (x_1x_2x_6x_7:\sigma')=(x_7),\
(x_1x_2x_4x_5:\sigma')=(x_4),\ (x_1x_2x_5x_7:\sigma')=(x_7).
\]
\item For $\sigma'=x_1x_2x_5x_7$, $(u_3:\sigma')=(x_4x_6)$, and we obtain
\[
(x_1x_2x_4x_7:\sigma')=(x_4),\ (x_1x_2x_6x_7:\sigma')=(x_6),\
(x_1x_2x_4x_5:\sigma')=(x_4),\ (x_1x_2x_5x_6:\sigma')=(x_6).
\]
\end{itemize}
\end{enumerate}
Taking the union of these three sets, we get
\[
T_2=\{x_1x_2x_4x_5,\ x_1x_2x_4x_6,\ x_1x_2x_4x_7,\ x_1x_2x_5x_6,\ x_1x_2x_5x_7,\ x_1x_2x_6x_7\}.
\]
Note that $T_2=T_1\cup \{x_1x_2x_4x_6, x_1x_2x_4x_7, x_1x_2x_6x_7\}$.
In other words, $T_2$ consists of all monomials $x_1x_2x_ix_j$ with $4\leq i<j\leq7$. Since $x_3$ does not divide $\sigma'\in T_2$, by similar arguments as in Step (1), we see that $T_3\cap (m.u_2\cap \Gamma)=\phi$ and by similar arguments as in Step (2), one obtains that 
 $T_3=T_2$. Now, for $i\geq 3$, it clearly follows by induction on $i,$ that 
 \begin{eqnarray*}
     T_{i+1}&=&\displaystyle\bigcup_{\sigma'\in T_i}\{\sigma_t\in\Gamma \mid (\sigma_t:\sigma')\ \text{is linear and it generates }\ (u_3:\sigma')\}\\
     &=& \displaystyle\bigcup_{\sigma'\in T_{i-1}}\{\sigma_t\in\Gamma \mid (\sigma_t:\sigma')\ \text{is linear and it generates }\ (u_3:\sigma')\}\\
     &=T_{i}.
 \end{eqnarray*}
 Therefore, 
\[
T=\{x_1x_2x_5^2\}\cup\{x_1x_2x_ix_j \mid 4\leq i<j\leq7\}.
\]
\end{example}
\section*{Acknowledgement}
The first author would like to thank the organisers of an NCM workshop held at Chennai Mathematical Institute, India, where this work was initiated. 
\bibliographystyle{amsplain}
\bibliography{mansi2}
	
\end{document}